\documentclass[a4paper,11pt,twoside]{amsart}

\usepackage{amssymb,amsthm,amsmath,amstext}
\usepackage{mathrsfs}  
\usepackage{bm}        
\usepackage{multirow}

\usepackage{graphicx}
\usepackage[top=1.2in,bottom=1.2in,left=1.4in,right=1.4in]{geometry}

\usepackage{stmaryrd}

\usepackage{amsfonts}
\usepackage{tikz}
\usepackage{mathtools}
\usetikzlibrary{arrows}
\usepackage{nicematrix}
\usepackage[colorlinks=true]{hyperref}
\usepackage[all]{xy}

\newtheorem{mainthm}{Theorem}

\newtheorem{theorem}{Theorem}
\newtheorem{proposition}{Proposition}
\newtheorem{corollary}{Corollary}
\newtheorem{lemma}{Lemma}

\theoremstyle{definition}
\newtheorem{definition}{Definition}

\theoremstyle{remark}
\newtheorem{remark}{Remark}

\newtheorem{example}{Example}

\renewcommand{\S}{\mathcal{S}}

\newcommand{\N}{\mathbb{N}}
\newcommand{\Z}{\mathbb{Z}}

\newcommand{\weakstarconv}{\xrightharpoonup{*}}

\newcommand{\rank}{\textrm{rank}}

\newcommand{\A}{\mathcal{A}}

\newcommand{\modulo}[1]{\left[\textrm{mod }  #1\right]}
\newcommand{\base}[2]{\left[#1\right]_{#2}}
\newcommand{\roots}{\mathcal{R}}
\newcommand{\define}[1]{\textit{ #1}}

\usepackage{marvosym,fancybox}

\title{Cesàro averages along polynomial times}
\author{Mathieu Sablik, Juan Pablo Sepúlveda}

\begin{document}
\begin{abstract}
We study Cesàro averages of probability measures under cellular automata along polynomial times. Under suitable algebraic hypotheses, we prove that linear cellular automata randomize harmonically mixing measures along every admissible polynomial. For cellular automata with equicontinuity points, we establish convergence for shift-ergodic measures with full support. The limits depend only on the value distributions of the polynomial modulo positive integers, and an explicit construction shows that this criterion is sharp.
\end{abstract}
\maketitle

\section{Introduction}

Cellular automata provide a natural setting for studying the
statistical evolution of discrete systems.
Given a cellular automaton $F:\A^\Z\to\A^\Z$ over a finite
alphabet and an initial probability measure $\mu$, one seeks
to describe the distributions $F^n\mu$ at large times.
Even when these distributions do not converge, their
Ces\`aro averages
\[
    \frac1N\sum_{n=1}^N F^n\mu
\]
may converge. Compactness guarantees the existence of
weak-$^\ast$ accumulation points, and a telescoping argument
shows that every such accumulation point is $F$-invariant.
If $\mu$ is invariant under the shift $\sigma$, these
accumulation points are also shift-invariant, since $F$
commutes with $\sigma$.

Characterization results for sets of accumulation points of Cesàro averages of iteration of a measure by
cellular automata can be found
in~\cite{Hellouin-Sablik-2018}.
When the Ces\`aro averages converge, the limiting measure
describes the long-term, time-averaged statistics of the
dynamics starting from a random configuration with law $\mu$.
Two classes of cellular automata for which these limits
are well understood are linear cellular automata and
cellular automata with equicontinuity points.

For suitable linear cellular automata, randomization is
driven by the propagation of information across increasingly
many coordinates. A central question is whether the dynamics
randomizes the initial measure, that is, whether the averages
converge to the uniform Bernoulli measure $\lambda$, which
is the Haar probability measure on the configuration group.
Following the work of Lind~\cite{Lind1984}, randomization
results were established under various assumptions on the
automaton and the initial
measure~\cite{Maass-Martinez-98,Ferrari_Ney_Maass_Martinez_99}.
Pivato and Yassawi
\cite{Pivato-Yassawi-2004-I,Pivato-Yassawi-2004-II}
developed a harmonic-analytic approach based on the
diffusion of characters and the notion of harmonically
mixing measures. This class includes fully supported
Bernoulli measures and stationary Markov measures with
strictly positive transition probabilities.

Cellular automata with equicontinuity points exhibit
a contrasting form of dynamical behavior.
In this setting, convergence of Ces\`aro averages arises
from a different mechanism.
Blocking words isolate finite regions whose evolution is
eventually periodic. Blanchard and
Tisseur~\cite{Blanchard_Tisseur_2000} used this structure
to establish convergence of ordinary Ces\`aro averages
under suitable assumptions on the initial measure.
In particular, their results apply to shift-ergodic
measures with full support when the automaton has an
equicontinuity point. The resulting limit generally
depends on both the automaton and the initial measure.

In this paper, we ask whether these convergence results
persist when the dynamics is sampled at polynomial times.
We call $P\in\Z[X]$ \emph{admissible} if it is nonconstant
and has positive leading coefficient. For such a polynomial,
choose $n_0\geq0$ so that $P(n)\geq0$ for all $n\geq n_0$,
and define
\[
    A_N^P(F,\mu)
    :=\frac1N\sum_{n=n_0}^{n_0+N-1}F^{P(n)}\mu.
\]
The choice of $n_0$ does not affect the accumulation points.
We study the convergence of these averages and the
dependence of their limits on $P$.

Polynomial sampling has a long history in ergodic theory.
Bourgain's polynomial ergodic theorem establishes
almost-sure convergence of polynomial averages of
$L^p$ functions, for $p>1$, in measure-preserving systems
\cite{Bourgain1988_on_the_maximal,
Bourgain1988_on_the_pointwise,Bourgain1989_final}.
Here, the initial measure need not be $F$-invariant,
and the object of study is the evolution of the measure
itself. Moreover, the telescoping argument available for
ordinary Ces\`aro averages no longer applies to general
polynomial times. Although shift-invariance of the initial
measure is preserved, an accumulation point of
$\left(A_N^P(F,\mu)\right)_{N\geq n_0}$ need not be $F$-invariant.

Our first result shows that randomization persists along
every admissible polynomial for a class of linear cellular
automata over finite cyclic groups. We say that $F$
\emph{$P$-randomizes} $\mu$ if
$A_N^P(F,\mu)\weakstarconv\lambda$.

\begin{mainthm}
Let $m\geq2$, and let $F$ be a linear cellular automaton
on $(\Z_{/m})^\Z$. Assume that, for every prime divisor
$p$ of $m$, the local rule of the induced automaton
modulo $p$ has at least two nonzero coefficients.
Then $F$ $P$-randomizes every harmonically mixing
probability measure for every admissible polynomial $P$.
\end{mainthm}

The main difficulty is that convergence along a set of
times of density one does not, by itself, imply convergence
along polynomial times. Our proof identifies sets of
diffusive times through patterns in their base-$p$
expansions. We establish a density-transfer theorem:
if a set of density one is closed under digit extension
in base $p$, its inverse image under any admissible
polynomial also has density one. The proof uses bounds
on the number of solutions of polynomial congruences
modulo powers of $p$. This yields polynomial diffusivity
over $\Z_{/p}$, which we extend to prime powers and then
to arbitrary finite cyclic groups under the assumptions
of Theorem~A.

For cellular automata with equicontinuity points,
polynomial averages also converge, but their limits
can depend on the polynomial. The relevant arithmetic
information is the distribution of its values modulo
positive integers. We define an equivalence relation
by writing $P\sim Q$ if $P$ and $Q$ have the same
value distributions modulo every positive integer.

\begin{mainthm}
The following statements hold.
\begin{enumerate}
    \item
    Let $F:\A^\Z\to\A^\Z$ be a cellular automaton
    with an equicontinuity point, and let $\mu$ be
    a shift-ergodic probability measure with full support.
    For every admissible polynomial $P$, the averages
    $A_N^P(F,\mu)$ converge in the weak-$^\ast$ topology
    to a probability measure $\nu_P^{F,\mu}$.
    Moreover, for all admissible polynomials $P,Q$,
    \[
        P\sim Q
        \quad\Longrightarrow\quad
        \nu_P^{F,\mu}=\nu_Q^{F,\mu}.
    \]

    \item
    There exist a cellular automaton $F_0$ with
    equicontinuity points and a fully supported
    Bernoulli measure $\mu_0$ such that, for all
    admissible polynomials $P,Q$,
    \[
        \nu_P^{F_0,\mu_0}=\nu_Q^{F_0,\mu_0}
        \quad\Longleftrightarrow\quad
        P\sim Q.
    \]
\end{enumerate}
\end{mainthm}

The convergence proof reduces local observations to
eventually periodic sequences. Sampling such a sequence
along $P(n)$ assigns weights determined by
$N_P(r,a)/r$, where $r$ is its period and $N_P(r,a):=\#\{j\in\Z/r\Z:P(j)=a\}$. To prove the second assertion, we construct an explicit
cellular automaton in which fixed walls separate finite
segments carrying circulating bits. For a suitable
Bernoulli measure, the polynomial limit determines every
quantity $N_P(r,a)$. Thus a single automaton and a single
initial measure distinguish all equivalence classes
of admissible polynomials.

The paper is organized as follows.
Section~2 introduces the dynamical and harmonic-analytic
preliminaries. Section~3 establishes the bounds for
polynomial congruences and the density-transfer theorem.
Section~4 proves Theorem~A.
Section~5 studies the equivalence relation $\sim$ and
proves Theorem~B.

\medskip
\noindent
\textbf{Acknowledgments.}
The authors thank Sebasti\'an Donoso for bringing
this problem to their attention.
\section{Basic definitions and introduction of the problem}

In this section we will introduce the main definitions used throughout this paper.

\subsection{Symbolic dynamics and cellular automata}

Let $\A$ be a finite nonempty set, called the \textit{alphabet},
and let $\A^{\Z}$ denote the set of bi-infinite sequences of
symbols in $\A$. Endowed with the product topology, where $\A$
has the discrete topology, $\A^{\Z}$ is a compact metrizable
space. A compatible metric is $d(x,y)= 2^{-\min\{|i|:x_i\neq y_i\}}$ if $x\neq y$ and $d(x,y)=0$ if $x=y$.
 
We denote by $\A^\ast$ the set of finite words over $\A$ and
by $|u|$ the length of a word $u$. For
$u\in\A^\ast$ and $i\in\Z$, the
\define{cylinder set} determined by $u$ at position $i$ is $[u]_i=\{x\in\A^\Z:x_{[i,i+|u|-1}=u\}$. We write $[u]=[u]_0$. Cylinder sets are clopen and form a basis for the topology of $\A^\Z$.

The \textit{shift map} $\sigma:\A^\Z\to\A^\Z$ is defined by $\sigma(x)_k=x_{k+1}$ for all $x\in\A^\Z$ and $k\in\Z$. The dynamical system $(\A^\Z,\sigma)$ is called the \textit{full shift}.

A \textit{cellular automaton} is a continuous map
$F:\A^\Z\to\A^\Z$ that commutes with the shift:
$F\circ\sigma=\sigma\circ F$.
We also refer to the pair $(\A^\Z,F)$ as a cellular automaton.
By the Curtis--Hedlund--Lyndon theorem~\cite{Hedlund-1969},
this is equivalent to the existence of a finite set
$\mathbb U\subset\Z$, called a \textit{neighbourhood},
and a \textit{local rule} $f:\A^{\mathbb U}\to\A$ such that
\[
    F(x)_i=f\bigl((x_{i+j})_{j\in\mathbb U}\bigr)
    \qquad\text{for all }x\in\A^\Z,\ i\in\Z.
\]
An integer $r\geq0$ is a radius for $F$ if its local rule
can be defined on the neighbourhood $[-r,r]\cap\mathbb Z$.

We study two classes of cellular automata: linear cellular
automata and cellular automata with equicontinuity points.

If $\A$ is a finite abelian group, written additively, then
$\A^\Z$ is a compact abelian group under coordinatewise
addition. A \textit{linear cellular automaton} is a
cellular automaton that is also a group homomorphism.
In this article, we focus on the case $\A=\Z_{/m}$, with
$m\geq2$. Every linear cellular automata on $(\Z_{/m})^\Z$ can be written as
\[
    F=\sum_{j\in\mathbb U}f_j\sigma^j,
    \qquad f_j\in\Z_{/m},
\]
where $\mathbb U\subset\Z$ is finite and the coefficients
act by coordinatewise multiplication.

The second class consists of cellular automata with
equicontinuity points. A configuration $x\in\A^\Z$ is an
\emph{equicontinuity point} of $F$ if, for every
$\varepsilon>0$, there exists $\delta>0$ such that, for every
$y\in\A^\Z$,
\[
    d(x,y)<\delta
    \quad\Longrightarrow\quad
    d(F^n(x),F^n(y))<\varepsilon
    \qquad\text{for all }n\geq0.
\]

\subsection{$P$-randomization}

Let $\mathcal M(\A^\Z)$ denote the space of Borel probability
measures on $\A^\Z$. Endowed with the weak-$^\ast$ topology,
this space is compact and metrizable.

For a cellular automaton $F:\A^\Z\to\A^\Z$ and a measure
$\mu\in\mathcal M(\A^\Z)$, we denote by $F\mu$ the
\define{pushforward measure}, defined by
\[
    (F\mu)(B)=\mu(F^{-1}(B))
    \qquad\text{for every Borel set }B\subseteq\A^\Z.
\]
A measure $\mu$ is \define{$F$-invariant} if $F\mu=\mu$.
The set $\mathcal M_\sigma(\A^\Z)$ of $\sigma$-invariant
probability measures is a compact subset of
$\mathcal M(\A^\Z)$. Since $F$ commutes with $\sigma$, if $\mu\in\mathcal M_\sigma(\A^\Z)$ then $F\mu\in\mathcal M_\sigma(\A^\Z)$.
 A measure $\mu\in\mathcal M_\sigma(\A^\Z)$ is
\define{$\sigma$-ergodic} if every Borel set $B$ satisfying
$\mu(\sigma^{-1}(B)\mathbin{\triangle}B)=0$ has measure
$0$ or $1$.

The \define{uniform Bernoulli measure} $\lambda$ is characterized by $\lambda([u]_i)=|\A|^{-|u|}$  for all $u\in\A^\ast$ and $i\in\Z$. It is $\sigma$-invariant and is also $F$-invariant whenever $F$ is surjective~\cite{Hedlund-1969}.

We study the accumulation points of Cesàro averages along
polynomial times, primarily for initial measures in
$\mathcal M_\sigma(\A^\Z)$.
An \define{admissible polynomial} is a nonconstant polynomial
$P\in\Z[X]$ such that $P(n)\underset{n\to\infty}{\longrightarrow}+\infty$.
Choose $n_0\geq0$ such that $P(n)\geq0$ for every $n\geq n_0$.
For $\mu\in\mathcal M(\A^\Z)$, define
\[
    A_N^P(F,\mu)
    =\frac1N\sum_{n=n_0}^{n_0+N-1}F^{P(n)}\mu.
\]
Changing $n_0$ affects only a bounded number of terms in each
average, so it does not change the weak-$^\ast$ accumulation
points. When the averages converge, we denote their limit by
\[
    \nu_P^{F,\mu}
    :=\lim_{N\to\infty}A_N^P(F,\mu).
\]
We say that $F$ \define{$P$-randomizes} $\mu$ if this limit
exists and equals $\lambda$.

\subsection{Harmonic analysis}

To study the Cesàro averages of linear cellular automata
using harmonic analysis, Pivato and Yassawi
\cite{Pivato-Yassawi-2004-I,Pivato-Yassawi-2004-II}
introduced the class of harmonically mixing measures.
We recall the relevant definitions and the Fourier criterion
for convergence to the uniform Bernoulli measure.

Let $\A$ be a finite abelian group, endowed with the discrete
topology, and let $\mathbb T^1$ denote the complex unit circle.
For a topological abelian group $G$, a \textit{character} is
a continuous group homomorphism $\chi:G\to\mathbb T^1$.
The set of characters, denoted by $\widehat G$, is a group
under pointwise multiplication. Its identity is the
\textit{trivial character}, denoted by $1$.

When $\A=\Z_{/m}$, the map
\[
    a\longmapsto\gamma^a
    \qquad\textrm{where}\qquad
    \gamma^a(g)=
    \exp\left(\frac{2\pi i}{m}ag\right),
\]
defines a canonical isomorphism between $\A$ and
$\widehat{\A}$.

Every character $\chi\in\widehat{\A^\Z}$ has a unique
representation
\[
    \chi(x)=\prod_{k\in\Z}\chi_k(x_k),
    \qquad x\in\A^\Z,
\]
where $\chi_k\in\widehat{\A}$ and all but finitely many
$\chi_k$ are trivial. We define the \textit{support} and
the \textit{rank} of $\chi$ by
\[
    \S(\chi)=\{k\in\Z:\chi_k\neq1\},
    \qquad
    \rank(\chi)=|\S(\chi)|.
\]

The uniform Bernoulli measure $\lambda$ is the Haar
probability measure on $\A^\Z$. A sequence
$(\mu_n)_{n\in\N}$ in $\mathcal M(\A^\Z)$ satisfies
\[
    \mu_n\weakstarconv\lambda
    \quad\Longleftrightarrow\quad
    \int_{\A^\Z}\chi\,d\mu_n\longrightarrow0
    \quad\text{for every }
    \chi\in\widehat{\A^\Z}\setminus\{1\}.
\]
Indeed, every nontrivial character has integral zero with
respect to $\lambda$, and finite linear combinations of
characters are uniformly dense in $C(\A^\Z)$.

Thus, to establish randomization, it suffices to show that
the integrals of nontrivial characters against the relevant
averaged measures tend to zero. The following definition introduced in~\cite{Pivato-Yassawi-2004-I} 
provides a useful way to control these integrals.

\begin{definition}[Harmonically mixing measure]
A probability measure $\mu\in\mathcal M(\A^\Z)$ is
\textit{harmonically mixing} if, for every $\varepsilon>0$,
there exists $R>0$ such that, for every
$\chi\in\widehat{\A^\Z}$,
\[
    \rank(\chi)>R
    \quad\Longrightarrow\quad
    \left|\int_{\A^\Z}\chi\,d\mu\right|<\varepsilon.
\]
\end{definition}

This class includes all Bernoulli measures with full support,
as well as stationary Markov measures with strictly positive
transition probabilities
\cite{Pivato-Yassawi-2004-I,Pivato-Yassawi-2004-II}.


\section{Polynomial congruence and density transfer}

In order to prove $P$-diffusion for linear cellular automata when $P$ is a polynomial, we need a sufficient condition ensuring that $P$ preserves sets of density $1$ under inverse images. More precisely, if $A\subseteq \mathbb{N}$ has density $1$, then $P^{-1}(A)=\{n\in\mathbb{N} \mid P(n)\in A\}$ should also have density $1$. In order to state such a condition, we need to investigate the distribution of roots modulo powers of a prime. First, we are going to prove some technical results which are of independent interest. 

\subsection{Roots of polynomials modulo powers of a prime}

In this subsection we will explore the distribution of the roots modulo powers of $p$. We will denote our polynomial as $P$ be an integer polynomial and $p$ be a prime number. For any $a\in\Z$ and $k\in\N$, denote

$$\roots(P,a,k)=\left\{n\in\llbracket0,p^k-1\rrbracket:P(n)\equiv a \modulo{p^k}\right\}$$ 

and

$$\widetilde{\roots}(P,a,k,k_0)=\left\{n\in \roots(P,a,k) : P'(n)\not\equiv 0\modulo{p^{k_0}}\right\}.$$

 This section is devoted to the study of the cardinalities of these sets, and their asymptotic behavior when $k\to\infty$ through Hensel's-Lemma-type of results. See  \cite{Bodin-Drouin-2026} for a reference on these ideas. 
 
 \begin{proposition}\label{prop:eventuallystuck}
Let $P\in\mathbb Z[X]$, $a\in\mathbb Z$, $k_0\geq 1$ and $p$ be a prime number. Then, for every
integer $k\geq k_0$,
\[
\bigl|\widetilde{\roots}(P,a,k,k_0)\bigr|
\leq p^{k_0-1}\bigl|\roots(P,a,k_0)\bigr|.
\]
\end{proposition}
\begin{proof}
Fix an integer $k\geq k_0$. Reduction modulo $p^{k_0}$ maps
$\widetilde{\roots}(P,a,k,k_0)$ into
$\widetilde{\roots}(P,a,k_0,k_0)$. Let $r\in\widetilde{\roots}(P,a,k_0,k_0)$ and set $s=v_p(P'(r))<k_0$ where  $v_p$ is the $p$-adic valuation, with $v_p(0)=+\infty$. Consider 
\[A=\left\{n\in\widetilde{\roots}(P,a,k,k_0): n\equiv r\modulo{p^{k_0}}\right\}.\] 
We claim that this set has at most $p^s$ elements.

If $A$ is empty, there is nothing to prove. Otherwise, fix an
element $m\in A$, and let $n\neq m$ be another element.
Since $m\equiv r\modulo{p^{k_0}}$, we have
\[
P'(m)\equiv P'(r)\modulo{p^{k_0}},
\]
and hence $v_p(P'(m))=s$. Moreover,
$n\equiv m\modulo{p^{k_0}}$, so $v_p(n-m)\geq k_0>s$. Since $P$ has integer coefficients, Taylor expansion gives
\[
P(n)-P(m)
=(n-m)\bigl(P'(m)+(n-m)Q\bigr)
\]
for some integer $Q$. The two terms inside the parentheses have
distinct valuations: the first has valuation $s$, while the second
is divisible by $p^{k_0}$. Consequently,
\[
v_p(P(n)-P(m))=v_p(n-m)+s.
\]
As $P(n)\equiv P(m)\equiv a\modulo{p^k}$, it follows that $v_p(n-m)\geq k-s$. Thus every element of $A$ is congruent to $m$ modulo $p^{k-s}$.
There are exactly $p^s$ representatives of this congruence class
in $\{0,\ldots,p^k-1\}$, proving the claim.

Summing over the possible values of $r$, we obtain
\[
\bigl|\widetilde{\roots}(P,a,k,k_0)\bigr|
\leq
\sum_{r\in\widetilde{\roots}(P,a,k_0,k_0)}
p^{v_p(P'(r))}.
\]
Finally, $v_p(P'(r))\leq k_0-1$ for every term in this sum, and
$\widetilde{\roots}(P,a,k_0,k_0)\subseteq\roots(P,a,k_0)$.
Therefore,
\[
\bigl|\widetilde{\roots}(P,a,k,k_0)\bigr|
\leq p^{k_0-1}\bigl|\roots(P,a,k_0)\bigr|,
\]
as required.
\end{proof}

The following trichotomy holds for lifting from level $\roots(P,a,k)$ to level $\roots(P,a,k+1)$: if the derivative is nonzero modulo $p$, there is exactly one lift; if it vanishes modulo $p$, there are either no lifts or exactly $p$ lifts. By repeating this logic, one can deduce that $|\roots(P,a,k+k')| \leq p^k |\roots(P,a,k')|\leq p^{k+k'}$ for every $k,k' \in \N$. The next proposition shows that the proportion of roots modulo $p^k$ tends to zero.

\begin{proposition}\label{prop.UpperBoundZero}
Let $p$ be a prime, $P\in\Z[X]$ be a nonconstant polynomial,
and $a\in\Z$. Then
\[
    \lim_{k\to\infty}\frac{|\roots(P,a,k)|}{p^k}=0.
\]
\end{proposition}

\begin{proof}
We argue by induction on the degree of $P$.

Suppose first that $P(X)=a_1X + a_2$, where $a_1\neq0$, and put $v=v_p(a_1)$.
For $k>v$, the congruence $a_1x + a_2\equiv a\modulo{p^k}$ has either no solutions or exactly $p^v$ solutions modulo $p^k$. Consequently,
\[
    \frac{|\roots(P,a,k)|}{p^k}\leq p^{v-k}\longrightarrow0.
\]

Now let $d\geq2$, assume that the result holds for every nonconstant
polynomial of degree less than $d$, and let $\deg P=d$.
Fix an integer $s\geq1$, and let $k\geq2s$.
We split the roots of $P(X)\equiv a\modulo{p^k}$ into two classes,
according to whether or not $P'(x)\equiv0\modulo{p^s}$.

The number of roots satisfying $P'(x)\equiv0\modulo{p^s}$ is at most $p^{k-s}|\roots(P',0,s)|$, since each residue class modulo $p^s$ has exactly $p^{k-s}$ representatives modulo $p^k$.

To count the roots satisfying $P'(x)\not\equiv0\modulo{p^s}$, group them by their residue classes
modulo $p^s$. In any such class containing a root, choose one root
$x\in\{0,\ldots,p^k-1\}$ and put
\[
    v=v_p(P'(x))<s.
\]
If $y\neq x$ is another root in the same class, Taylor's formula gives
\[
    P(y)-P(x)
    =(y-x)\bigl(P'(x)+(y-x)H\bigr)
\]
for some integer $H$.
Since $v_p(y-x)\geq s>v$, we have
\[
    v_p\bigl(P'(x)+(y-x)H\bigr)=v.
\]
It follows that
\[
    v_p\bigl(P(y)-P(x)\bigr)=v_p(y-x)+v.
\]
Both $x$ and $y$ are roots modulo $p^k$, so $y\equiv x\modulo{p^{k-v}}$.
Thus, including $x$ itself, there are at most $p^v\leq p^{s-1}$
roots in this residue class modulo $p^s$.
As there are $p^s$ residue classes modulo $p^s$, the total number
of roots satisfying $P'(x)\not\equiv0\modulo{p^s}$ is at most
$p^{2s-1}$.

Combining the two bounds, we obtain for $k\geq2s$
\[
    \frac{|\roots(P,a,k)|}{p^k}
    \leq
    \frac{|\roots(P',0,s)|}{p^s}+p^{2s-1-k}.
\]
Keeping $s$ fixed and letting $k\to\infty$ yields
\[
    \limsup_{k\to\infty}\frac{|\roots(P,a,k)|}{p^k}
    \leq \frac{|\roots(P',0,s)|}{p^s}.
\]
Since $P'$ is a nonconstant polynomial of degree $d-1$,
the induction hypothesis shows that the right-hand side tends
to zero as $s\to\infty$. This completes the induction.
\end{proof}

\subsection{Preservation of density 1 under preimage}

Let $A\subset\N$. Define the upper and lower density of $A$ by
$$\overline{\delta}(A)=\limsup_{n\to\infty}\frac{|A\cap\llbracket0,n-1\rrbracket|}{n}\textrm{ and }\underline{\delta}(A)=\liminf_{n\to\infty}\frac{|A\cap\llbracket0,n-1\rrbracket|}{n}.$$

For $n\in\N$, denote $\base{n}{p}$ the word on the alphabet $\llbracket0,p-1\rrbracket$ corresponding to the expansion of $n$ in base $p$. 

\begin{definition}
 A set $A\subset\N$ is \define{closed under digit extension in base $p$} if  for every $n\in A$, for every $n'\in\N$, for every $k\in\N$ such that $n\leq p^k-1$, one has 
 \[n'\equiv n\modulo{p^k}\Longrightarrow n'\in A.\]
\end{definition}

For example, the set of integers whose finite base $p$ expansion contains a fixed nonempty word is closed under digit extension and has density one. Indeed, testing disjoint blocks of a fixed length gives exponentially decreasing proportions of words avoiding that pattern.

\begin{theorem} \label{thm:polinomswork}
Let $P$ be an admissible non-constant polynomial. Let $A\subset \N$ be closed under digit extension in base $p$ such that $\underline{\delta}(A)=1$. Then
$$\underline{\delta}\left(\left\{n\in\N:P(n)\in A\right\}\right)=1.$$
\end{theorem}
\begin{proof}
Let $\epsilon>0$. If $P$ is linear, choose $k_0\geq1$ such that $k_0>v_p(P')$; then $\mathcal R(P',0,k_0)=\varnothing$. Otherwise, Proposition~\ref{prop.UpperBoundZero} provides an integer $k_0\geq1$ such that
\[
    \frac{|\mathcal R(P',0,k_0)|}{p^{k_0}}
    \leq\epsilon.
\] Let $k\geq k_0$. Consider the fiber of  $\roots(P',0,k_0)$ 
$$
D_{k,k_0}=\left\{0\le n<p^k: P'(n) \equiv0\modulo{p^{k_0}}\right\}.
$$

One has $|D_{k,k_0}|=p^{k-k_0}|\mathcal R(P',0,k_0)|$. Moreover, for each $a \in \llbracket0,p^k-1\rrbracket$ one has the decomposition 
\[
\roots(P,a,k) = (\roots(P,a,k) \cap D_{k,k_0}) \ \cup \ \widetilde{\roots}(P,a,k,k_0),
\]

\noindent where the union is disjoint. For all sufficiently large $n$, if
$P(n)\bmod p^k$ belongs to $A$, then $P(n)\in A$
by closure under digit extension.
Thus, up to finitely many exceptions,
$P(n)\notin A$ implies $P(n)\bmod p^k\notin A$. Thus, we get: 
\begin{eqnarray*}
\overline{\delta}\left(\left\{ n \in\N:P(n)\notin A\right\}\right)
&\leq&\frac{1}{p^k}\sum_{a\in \llbracket0,p^k-1\rrbracket\setminus A} |\roots(P,a,k)| \\
&\leq& \frac{1}{p^k}\bigg(\sum_{a\in \llbracket0,p^k-1\rrbracket\setminus A} | (\roots(P,a,k) \cap D_{k,k_0})| \\
&&+ \sum_{a\in \llbracket0,p^k-1\rrbracket\setminus A} |\widetilde{\roots}(P,a,k,k_0)|\bigg)\\
&\leq&\frac{|\roots(P',0,k_0)|}{p^{k_0}}+\frac{1}{p^{k}}\sum_{a\in \llbracket0,p^k-1\rrbracket\setminus A}|\widetilde{\roots}(P,a,k,k_0)|\\
&\leq&\epsilon+p^{2k_0-1}\frac{|\llbracket0,p^k-1\rrbracket\setminus A|}{p^k}.
\end{eqnarray*}

\noindent where the second term of the last inequality comes from Proposition \ref{prop:eventuallystuck}.

As $\liminf_{k\to\infty}\frac{|\llbracket0,p^k-1\rrbracket\setminus A|}{p^k}\leq1-
\underline{\delta}(A)=0$, we deduce that $$\underline{\delta}\left(\left\{ n \in\N:P(n)\in A\right\}\right)=1.$$

\end{proof} 
\section{$P$-randomization for linear cellular automata}

The purpose of this section is to prove $P$-diffusivity for some classes of linear cellular automata when $P$ is a polynomial. The proof follows the same spirit as the original (Theorem 15 in \cite{Pivato-Yassawi-2004-I}), although using a more combinatorial argument and slightly simplifying some ideas in order to apply the previous technical result. Then we apply this result to obtain $P$-diffusivity when the linear cellular automata is defined on $\Z_{/n}^\Z$ for some $n$.  


\subsection{$P$-diffusivity to show $P$-randomization}
 
In~\cite{Pivato-Yassawi-2004-I}, the authors introduce the notion of diffusive linear cellular automata. To study Cesàro averages along polynomial time, we introduce the notion of diffusion along polynomial time. The definition given in~\cite{Pivato-Yassawi-2004-I} corresponds to the special case $P(X)=X$.

\begin{definition}
Let $P\in\Z[X]$ be an admissible polynomial. We say that a linear cellular automaton $F$ is $P$-\textit{diffusive in density} if for every non-trivial $\chi\in\widehat{\A^{\Z}}$ there is a set $\mathbb{J}_\chi$ of density one such that:
    \[
    \lim_{\substack{n\to\infty\\n \in \mathbb{J}_\chi}}\rank(\chi\circ F^{P(n)})= \infty
    \]
 \end{definition}

Similarly to the standard randomization~\cite{Pivato-Yassawi-2004-I}, we have the following implication. 

\begin{proposition}
    Let $P\in\Z[X]$ be an admissible polynomial. If $F$ is $P$-diffusive in density, then $F$ $P$-randomizes any harmonically mixing measure.
 \end{proposition}
\begin{proof}
  Let $\mu$ be a harmonically mixing measure, for every nontrivial character $\chi$, there exist $\mathbb{J}_\chi$ such that
    \[
    \int \chi dF^{P(n)}\mu \underset{\substack{n\to\infty\\n \in \mathbb{J}_\chi}}{\longrightarrow} 0.
    \]

Thus the integral of $\chi$ against the measure $A_N^P(F,\mu)$ goes to $0$ when $N\to\infty$. We deduce that $A_N^P(F,\mu)$ converges toward the uniform Bernoulli measure so $F$ $P$-randomizes $\mu$.
\end{proof}

\subsection{$P$-diffusivity on $\Z_{/p}$}

First, let us establish some notation. Let $p$ be a prime number. Write the base $p$ decomposition of $N\in\N$ as $N = \sum_{i\in\N}N^{[i]}p^i$, where $N^{[i]} \in \llbracket0, p-1\rrbracket$ is called \textit{the $i$-th digit of $N$ in base $p$}. The base $p$ decomposition of $N$ can be seen as a word, called the \define{digit word} of $N$. It is read from least to most significant digit.
We begin with a useful Lemma.

\begin{lemma}[Digit patterns and character rank]
\label{lemma:goodwordmeansbigrange}
Let $p$ be prime, and  $F$ be a linear cellular automaton on
$(\Z_{/p})^{\Z}$ with at least two nonzero coefficients. Let $\Gamma$ denote the diameter of its set of nonzero shifts. Let $\chi$ be a nontrivial character of $(\Z_{/p})^{\Z}$,
and let $\ell$ be the diameter of its support.

For $N=\sum_{i\geq0}N^{[i]}p^i$, with $0\leq N^{[i]}<p$, define
\[
 \mathcal T_\chi(N)=
 \bigl\{t\in\N:
 p^t>\ell,\quad
 N^{[t]}=\cdots=N^{[t+\Gamma-1]}=0,\quad
 N^{[t+\Gamma]}=1\bigr\}.
\]
Thus $\mathcal T_\chi(N)$ records occurrences of the word $0^\Gamma1$,
read from the least significant digit towards the most significant digit,
whose starting index $t$ satisfies $p^t>\ell$.
Then
\[
 \rank(\chi\circ F^N)\geq|\mathcal T_\chi(N)|.
\]
\end{lemma}

\begin{proof} Assume that $F=\sum_{i=s_-}^{s_+}a_i\sigma^i$ with $a_{s_-}\ne 0$ and $a_{s_+}\ne 0$, so $\Gamma=s_+-s_-\geq 1$ since $F$ has at least two nonzero coefficients. Define
\[
 G=a_{s_-}^{-1}\sigma^{-s_-}\circ F.
\]
Then, for some $1\leq d\leq\Gamma$,
\[
 G=\textrm{Id}+\sum_{j=d}^{\Gamma}g_j\sigma^j,
 \qquad g_d\neq0,\qquad g_\Gamma\neq0,
\]
where coefficients between $d$ and $\Gamma$ may vanish.
All scalar maps and shifts commute with $G$, so
\[
 F^N=G^N\circ(a_{s_-}^N\sigma^{Ns_-}).
\]
Precomposing a character with a shift translates its support;
precomposing it with multiplication by a nonzero scalar multiplies
all its coefficients by that scalar.
Neither operation changes its rank. Consequently, $\rank(\chi\circ F^N)=\rank(\chi\circ G^N)$.

Likewise, translating the support of $\chi$ does not change its rank
after composition with $G^N$, since $G$ commutes with the shift.
We may therefore assume that the smallest support index of $\chi$ is zero.
Writing $\zeta=\exp(2\pi i/p)$, we then have
\[
 \chi(x)=\zeta^{\sum_{i=0}^{\ell}c_i x_i},
 \qquad c_i\in\Z_{/p},\qquad c_0\neq0.
\]
Exponents of $\zeta$ are interpreted modulo $p$.

Fix $t\in\mathcal T_\chi(N)$. The prescribed digits imply $N=v+p^{t+\Gamma}h$ with $0\leq v<p^t$ and $h\equiv1\modulo{p}$. Thus $G^N=G^v\circ(G^{p^{t+\Gamma}})^h$.

Since every displacement used by $G$ lies between $0$ and $\Gamma$,
the character $\psi=\chi\circ G^v$ can be written as
\[
 \psi(x)=\zeta^{\sum_{i=0}^{\ell+\Gamma v}b_i x_i}
\]
for some $b_i\in\Z_{/p}$.
Moreover, $b_0=c_0$ since the only way to contribute to coordinate zero
is to start from coordinate zero in $\chi$ and choose displacement
zero at every step, whose coefficient is always one.
The assumptions on $t$ and $v$ yield
\[
 \ell+\Gamma v<(1+\Gamma)p^t\leq p^{t+\Gamma},
\]
since $1+\Gamma\leq2^\Gamma\leq p^\Gamma$.

The summands defining $G$ are commuting linear maps over $\Z_{/p}$. The characteristic-$p$ binomial identity therefore gives
\[
 G^{p^{t+\Gamma}}=\textrm{Id}+\sum_{j=d}^{\Gamma}g_j^{p^{t+\Gamma}}\sigma^{jp^{t+\Gamma}} =\textrm{Id}+\sum_{j=d}^{\Gamma}g_j\sigma^{jp^{t+\Gamma}}.
\]

The second equality follows from Fermat's little theorem, which states that $ \forall a,s\in\N \ a^{p^s} = a \modulo{p}$, applied to $a = g_j, \ s= t+\Gamma$.

Consequently, there are coefficients $\beta_j\in\Z_{/p}$, only finitely
many of which are nonzero, such that
\[
 (G^{p^{t+\Gamma}})^h=\sum_{j=0}^{h\Gamma}\beta_j\sigma^{jp^{t+\Gamma}}.
\]
We claim that $\beta_d=g_d$.
Indeed, the smallest positive displacement in $G^{p^{t+\Gamma}}$ is $dp^{t+\Gamma}$.
To obtain displacement $dp^{t+\Gamma}$ in a composition of $h$ copies of $G^{p^{t+\Gamma}}$,
one must choose displacement $dp^{t+\Gamma}$ in exactly one copy and
displacement zero in every other copy.
There are $h$ such choices, each with coefficient $g_d$.
Hence $\beta_d=hg_d=g_d\neq0$, because $h\equiv1\modulo{p}$.

Now
\[
 (\chi\circ G^N)(x)
 =\bigl(\psi\circ(G^{p^{t+\Gamma}})^h\bigr)(x)
 =\zeta^{\sum_{i=0}^{\ell + v\Gamma}\sum_{j=0}^{h\Gamma}b_i\beta_j x_{i+jp^{t+\Gamma}}}.
\]
A contribution to coordinate $dp^{t+\Gamma}$ must satisfy $i+jp^{t+\Gamma}=dp^{t+\Gamma}$ with
$0\leq i\leq \ell+\Gamma v<p^{t+\Gamma}$.
The unique possibility is $i=0$ and $j=d$.
Thus the coefficient of coordinate $dp^{t+\Gamma}$ is exactly
\[
 b_0\beta_d=c_0g_d\neq0.
\]

Every $t\in\mathcal T_\chi(N)$ therefore supplies a nonzero
coefficient of $\chi\circ G^N$ at coordinate $dp^{t+\Gamma}$.
These coordinates are distinct for distinct $t$, because $d\geq1$.
It follows that
\[
 \rank(\chi\circ G^N)\geq|\mathcal T_\chi(N)|.
\]
\end{proof}

Now we are going to prove the main theorem of this section.

\begin{theorem} \label{thm:main}
    Let $p\in\N$ be a prime number, $P\in \Z[X]$ admissible, and $F$ a linear cellular automaton on $\Z_{/p}^{\Z}$ with at least two nonzero coefficients. Then $F$ is $P$-diffusive in density.
\end{theorem}
\begin{proof}
Let $\chi$ be a nontrivial character of diameter $\ell$ and $M\geq1$. Setting
\[
 A_{\chi,M}=\left\{N\in\N:|\mathcal T_\chi(N)|>M\right\}
\]
the previous Lemma gives
\[
 N\in A_{\chi,M}\quad\Longrightarrow\quad \rank\left(\chi\circ F^N\right)>M.
\]

If $a<p^k$, every occurrence counted in $\mathcal T_\chi(a)$ ends
below index $k$, because its last digit is $1$.
Adding $bp^k$ preserves all these digits, meaning this property is \textit{closed under digit extension}.

Choose $t_0\geq0$ with $p^{t_0}>\ell$.
For $K\geq M+1$, consider the $K$ disjoint digit blocks of length $\Gamma +1$ starting at
$t_0,t_0+(\Gamma+1),\ldots,t_0+(K-1)(\Gamma+1)$.
Let $E_K$ be the set of integers for which at least $M+1$ of these
blocks equal $0^\Gamma1$.
Then $E_K\subseteq A_{\chi,M}$, and membership in $E_K$ depends
only on the residue class modulo $p^{t_0+K(\Gamma+1)}$.

For $0\leq j\leq M$, the number of residues modulo
$p^{t_0+K(\Gamma+1)}$ for which exactly $j$ of the chosen blocks equal
$0^\Gamma1$ is
\[
p^{t_0}\binom Kj(p^{\Gamma+1}-1)^{K-j}.
\]
Indeed, there are $\binom Kj$ ways to choose the $j$ matching
blocks. Each remaining block can be any of the $p^{\Gamma+1}-1$
other words of length $\Gamma+1$, while the first $t_0$ digits
can be chosen arbitrarily.

Since $E_K$ is a union of residue classes modulo
$p^{t_0+K(\Gamma+1)}$, it has natural density
\[
\delta(E_K)
=1-\frac{1}{p^{K(\Gamma+1)}}
  \sum_{j=0}^{M}\binom Kj(p^{\Gamma+1}-1)^{K-j}.
\]
For each fixed $j$, the corresponding summand satisfies
\[
\frac{\binom Kj(p^{\Gamma+1}-1)^{K-j}}{p^{K(\Gamma+1)}}
=
\frac{\binom Kj}{(p^{\Gamma+1}-1)^j}
\left(1-p^{-\Gamma-1}\right)^K
\longrightarrow0,
\]
because the binomial coefficient grows at most polynomially
in $K$, whereas the last factor decays exponentially.
As $M$ is fixed, it follows that $\delta(E_K)\to1$.

Finally, $E_K\subseteq A_{\chi,M}$ gives
$\underline\delta(A_{\chi,M})\geq\delta(E_K)$ for every $K$.
Letting $K\to\infty$, we conclude that $A_{\chi,M}$ has
natural density one.

By Theorem~\ref{thm:polinomswork}, for every $M\geq1$,
the set $B_M=\{n\geq n_0: \rank(\chi\circ F^{P(n)})\leq M\}$ has density zero. Choose a strictly increasing sequence $(N_M)_{M\geq1}$,
with $N_1\geq n_0$, such that
\[
 \frac{|B_M\cap[0,N)|}{N}\leq\frac1M
 \qquad\text{for every }N\geq N_M.
\]
Define
\[
 J_\chi=
 \bigcup_{M\geq1}
 \bigl([N_M,N_{M+1})\cap\mathbb N\bigr)\setminus B_M.
\]
For $N_M\leq N<N_{M+1}$, since $B_j\subseteq B_M$
for $j\leq M$, we have
\[
 |[0,N)\setminus J_\chi|
 \leq N_1+|B_M\cap[0,N)|
 \leq N_1+\frac{N}{M}.
\]
Hence $J_\chi$ has density one.
Moreover, the rank is greater than $M$ on
$J_\chi\cap[N_M,N_{M+1})$.
Therefore
\[
 \rank(\chi\circ F^{P(n)})\longrightarrow\infty
 \qquad\text{as }n\to\infty,\quad n\in J_\chi.
\]
\end{proof}

\begin{corollary}
    Let $p\in\N$ a prime number, $P\in \Z[X]$  be an
admissible polynomial,  $F$ a linear cellular automaton on $(\mathbb Z/p\mathbb Z)^{\mathbb Z}$ with at least two nonzero coefficients and $\mu$ be a harmonically mixing measure. Then 
\[
 \frac1N\sum_{n=n_0}^{n_0+N-1}
 F^{P(n)}\mu
 \weakstarconv
 \lambda,
\]
where  $n_0$ is chosen so that $P(n)\geq0$
for every $n\geq n_0$.
    
    \end{corollary}

\subsection{$P$-diffusivity on $\Z_{/m}$}

\begin{theorem}
Let $m\geq2$, let $P\in\mathbb Z[X]$ be an
admissible polynomial, and let $F:\mathbb Z_{/m}^{\mathbb Z}\longrightarrow\mathbb Z_{/m}^{\mathbb Z}$
be a linear cellular automaton.

Suppose that, for every prime divisor $p$ of $m$,
the local rule of the induced linear cellular
automaton modulo $p$ has at least two nonzero
coefficients. Then $F$ is $P$-diffusive in density.

Consequently, for every harmonically mixing
probability measure $\mu$ on
$(\mathbb Z_{/m})^{\mathbb Z}$,
\[
 \frac1N\sum_{n=n_0}^{n_0+N-1}
 F^{P(n)}\mu
 \weakstarconv
 \lambda,
\]
where  $n_0$ is chosen so that $P(n)\geq0$
for every $n\geq n_0$.
\end{theorem}
\begin{proof}
Let $m\in\N$, such that $m=\prod_{j=1}^{k}p_j^{r_j}$ is its prime power decomposition. By the Chinese remainder theorem,
\[
 (\mathbb Z_{/m})^{\mathbb Z}
 \cong
 \prod_{j=1}^{k}
 (\mathbb Z_{/(p_j^{r_j})})^{\mathbb Z},
 \qquad\textrm{and}\qquad
 F=\prod_{j=1}^{k}F_j,
\]

Every character decomposes accordingly as
$\chi=\prod_j\chi_j$ with  $\chi_j \in \widehat{\Z_{/p_j^{r_j}}}^{\Z}
$ with
\[
 \operatorname{supp}(\chi\circ F^t)
 =
 \bigcup_j\operatorname{supp}(\chi_j\circ F_j^t).
\]
Since a nontrivial character has a nontrivial
component, it suffices to prove diffusivity
in density for each prime-power factor.

Now consider a prime-power factor, and write $F$ for the induced
linear cellular automaton on $(\mathbb Z/p^r\mathbb Z)^{\mathbb Z}$.
Let $\chi$ be a nontrivial character, represented by finitely
supported coefficients $c_i\in\mathbb Z/p^r\mathbb Z$:
\[
    \chi(x)=
    \exp\left(\frac{2\pi i}{p^r}\sum_i c_i x_i\right).
\]
Let $s<r$ be the largest integer such that every $c_i$ is
divisible by $p^s$. Write $c_i=p^s d_i$, where $d_i\in\mathbb Z/p^{r-s}\mathbb Z$. At least one $d_i$ is nonzero modulo $p$. Hence the reductions
$\bar d_i=d_i\modulo p$ define a nontrivial character
$\bar\chi$ on $(\mathbb Z/p\mathbb Z)^{\mathbb Z}$.

Let $G$ be the linear cellular automaton obtained by reducing the coefficients of $F$
modulo $p$. For every $t\geq0$, write
\[
    \chi\circ F^t(x)=
    \exp\left(\frac{2\pi i}{p^r}
    \sum_i p^s e_i^{(t)}x_i\right),
\]
where $e_i^{(t)}\in\mathbb Z/p^{r-s}\mathbb Z$.
Since reduction modulo $p$ commutes with iteration and
composition, the coefficients of $\bar\chi\circ G^t$
are precisely $e_i^{(t)}\modulo p$.
Thus
\[
    e_i^{(t)}\not\equiv0\modulo p
    \quad\Longrightarrow\quad
    p^s e_i^{(t)}\not\equiv0\modulo{p^r},
\]
and consequently
\[
    \operatorname{rank}(\chi\circ F^t)
    \geq
    \operatorname{rank}(\bar\chi\circ G^t).
\]

By assumption, $G$ has at least two nonzero coefficients.
Theorem~\ref{thm:main} therefore provides a set
$J\subseteq\mathbb N$ of density one such that
\[
    \operatorname{rank}(\bar\chi\circ G^{P(n)})
    \longrightarrow\infty
    \qquad\text{as }n\to\infty,\ n\in J.
\]
The same holds for $\operatorname{rank}(\chi\circ F^{P(n)})$.
Since $\chi$ was arbitrary, this proves $P$-diffusivity
in density for the prime-power factor.

Finally, the Chinese remainder decomposition then yields $P$-diffusivity in density on $(\mathbb Z/m\mathbb Z)^{\mathbb Z}$and so $P$-randomization. 
\end{proof}

\section{Polynomial Ces\`aro Limits for Cellular Automata with Equicontinuity Points}

In this section, we study the convergence of
polynomial Ces\`aro averages for cellular automata
with equicontinuity points. We first recall that a cellular automaton $F:\A^\Z\to\A^\Z$ admits $x\in\A^\Z$ as
\emph{equicontinuity point} if, for every
$\varepsilon>0$, there exists $\delta>0$ such that,
for every $y\in\A^\Z$,
\[
 d(x,y)<\delta
 \quad\Longrightarrow\quad
 d(F^n(x),F^n(y))<\varepsilon
 \qquad\text{for all }n\geq0.
\]

In dimension one, equicontinuity points can be
described combinatorially using blocking words~\cite{Kurka-1997}.

\begin{definition}[Blocking word]
Let $F:\A^\Z\to\A^\Z$ be a cellular automaton
with radius $r\geq1$.
A word $w\in\A^\ell$ is \emph{blocking} for $F$
if there exist integers $p$ and $s$ satisfying $0\leq p$, $r\leq s$ and $p+s\leq\ell$ such that, for every pair $x,y\in\A^\Z$,
\[
 x|_{[0,\ell-1]}=y|_{[0,\ell-1]}=w
 \quad\Longrightarrow\quad
 F^n(x)|_{[p,p+s-1]}
 =
 F^n(y)|_{[p,p+s-1]}
 \qquad\text{for all }n\geq0.
\]
Thus, an occurrence of $w$ determines the entire
future evolution of a protected interval,
independently of the surrounding configuration.
\end{definition}

A one-dimensional cellular automaton on the full
shift admits an equicontinuity point if and only
if it admits a blocking word. Moreover, any
configuration containing occurrences of a fixed
blocking word arbitrarily far to the left and
to the right is an equicontinuity point.

\subsection{An equivalence relation on $\Z[X]$}
 We first define an equivalence relation which allows to characterize the Cesàro averages in function of the polynomial.

\begin{definition}
For $r\geq1$ and $a\in\Z/r\Z$, define
\[
 N_P(r,a)=\#\{j\in\Z/r\Z:P(j)=a\}.
\]
Write $P\sim Q$ if $N_P(r,a)=N_Q(r,a)$ for every $r\geq1$ and
every $a\in\Z_{/r}$. This is an equivalence relation on $\Z[X]$.
\end{definition}

All moduli are included in this definition, not only primes. Since
$P(n+r)\equiv P(n)\modulo{r}$, the probability distribution $\frac{N_P(r,a)}{r}$
is precisely the asymptotic distribution of $P(n)$ modulo $r$.

\begin{example}
We give some examples of equivalent or non-equivalent polynomials
 \begin{itemize}
\item If $P=X^2$ and $Q(X)=2X^2$ then $N_P(3,1)=2$ and $N_Q(3,1)=0$. Thus $P\not\sim Q$. 
\item Let $Q(X)=P(\epsilon X+c)$ where $\epsilon=\pm 1$ and $c\in\Z$. Since $x\mapsto \epsilon x+c \modulo{r}$ is bijective on $\Z/r\Z$ for any $r\in\N$, then $P\sim Q$.
\item If $P=X(X-1)$ and $Q=P(2X)$ then $P\sim Q$. This equivalence   cannot be obtained by the previous transformation since the two polynomials have distinct leading coefficients.

Indeed, fix $r$ and $a\modulo{r}$. If $r$ is odd, multiplication by
$2$ is a bijection modulo $r$, so $N_Q(r,a)=N_P(r,a)$.

If $r$ is even, parity is well defined on residue classes modulo $r$.
The involution $j\mapsto1-j$ exchanges even and odd classes and
preserves $P(j)$, since $P(1-j)=P(j)$. Exactly half the solutions of
$P(j)=a$ are therefore even. Meanwhile, $j\mapsto2j$ reaches each even
class exactly twice. Consequently,
\[
 N_Q(r,a)=2\#\{j\bmod r:j\text{ is even},\ P(j)=a\}=N_P(r,a).
\]
\end{itemize}
\end{example}

\begin{proposition}
  If $P,Q\in\Z[X]$ nonconstant have different degrees then $P\not\sim Q$.
\end{proposition}
 \begin{proof}
Assume that $\textrm{deg}(P)> \textrm{deg}(Q)\geq 1$.
Choose $a\in\mathbb Z$ outside the finitely many values
$P(z)$ with $P'(z)=0$ for $z\in\mathbb{C}$. Then $P-a$ is squarefree. Since every nonconstant squarefree polynomial in $\mathbb Z[X]$
splits into distinct linear factors modulo infinitely
many primes by the corollary of Theorem 5, p. 258 of \cite{Gerst-Brillhart-1971}, we deduce that $P-a$ has $\textrm{deg}(P)$ distinct roots
modulo infinitely many primes $p$.
Discarding the finitely many primes dividing the leading
coefficient of $Q$, we obtain
\[
 N_P(p,a)=\textrm{deg}(P)>\textrm{deg}(Q)\geq N_Q(p,a),
\]
since $Q-a$ has at most $\textrm{deg}(Q)$ roots.
Hence $P\not\sim Q$.
\end{proof}

The question of whether two polynomials are equivalent is related
to Davenport's problem, which asks when two polynomials have the
same value sets modulo almost all primes.
This problem has been studied extensively; see, for instance,
Fried~\cite{Fried1973} and M\"uller and V\"olklein~\cite{MuellerVoelklein1996}.
For our purposes, Fried's theorem yields an explicit description
of $\sim$ for monic polynomials that are indecomposable over
$\mathbb Q$.

\begin{proposition}
\label{prop:monic-equivalence}
Let $P,Q\in\mathbb Z[X]$ be monic polynomials of degree at
least two, both indecomposable over $\mathbb Q$. Then
$P\sim Q$ if and only if
\[
    Q(X)=P(\varepsilon X+c)
\]
for some $\varepsilon\in\{-1,1\}$ and $c\in\mathbb Z$.
In particular, $P$ and $Q$ have the same degree, and
$\varepsilon=-1$ is possible only when this degree is even.
\end{proposition}

\begin{proof}
Suppose that $P\sim Q$. Then $P$ and $Q$ have the same
value sets modulo every prime. By Fried's theorem on Davenport's problem
\cite[Theorem~2]{Fried1973}, there exist
$\alpha\in\mathbb Q^\times$ and $\beta\in\mathbb Q$
such that $Q(X)=P(\alpha X+\beta)$.

Writing $d=\deg P=\deg Q$ and comparing leading
coefficients gives $\alpha^d=1$. Thus $\alpha\in\{-1,1\}$,
with $\alpha=-1$ possible only if $d$ is even.
Moreover, $P(\beta)=Q(0)$, so $\beta$ is a rational root
of the monic polynomial $P(X)-Q(0)\in\mathbb Z[X]$.
Consequently, $\beta\in\mathbb Z$.

Conversely, the map $x\mapsto\varepsilon x+c$ is a
bijection modulo every positive integer. Hence
$P$ and $P(\varepsilon X+c)$ have identical value
distributions modulo every positive integer.
\end{proof}

For decomposable polynomials, since $N_{H\circ P}(m,a)=
    \sum_{\substack{b\in\mathbb Z/m\mathbb Z\\H(b)=a}}
    N_P(m,b)$ we deduce that if $P\sim Q$ then $H\circ P\sim H\circ Q$ where $P,Q,H\in\mathbb Z[X]$. However the converse does not hold in general, even for polynomials with positive leading coefficients. Indeed, let
$P(X)=3X+1$, $Q(X)=3X-1$, and $H(X)=X^2$.
Then $P\not\sim Q$, since their value sets modulo $3$
are different. However, $(H\circ Q)(X)=(H\circ P)(-X)$, so $H\circ P\sim H\circ Q$.

\subsection{Convergence for any $\sigma$-ergodic measure with full support}

Let $F$ be a cellular automaton with an equicontinuity point, and let $\mu$ be a shift-ergodic probability measure with full support. We prove that the Cesàro averages along every admissible polynomial $P$ converge to a measure $\nu_P^{F,\mu}$. The argument adapts ideas from Theorem 3.1 of  \cite{Blanchard_Tisseur_2000} to polynomial times. It also shows that polynomials with the same value distributions modulo every positive integer give rise to the same limit measure.
\begin{theorem} \label{thm:cesar_equic_converge}
Suppose $F:\A^\Z\to \A^\Z$ has an equicontinuity point, and $\mu$
is shift-ergodic with full support. Then, for any admissible  polynomial $P$ (and $P(n)\geq 0$ for any $n\geq n_0$), the Cesàro averages along $P(n)$ converge  
    \[
     \frac{1}{N}\sum_{n=n_0}^{n_0+N-1}F^{P(n)}\mu \weakstarconv\nu_P^{F,\mu}.\]

Moreover $P\sim Q$ implies $\nu_P^{F,\mu}=\nu_Q^{F,\mu}$. 
\end{theorem}
\begin{proof}
Fix $k\geq0$ and $u\in \A^{2k+1}$.

Since $F$ has an equicontinuity point, there exists
a blocking word $B$. We choose $B$ so that its
protected band has width at least the radius of $F$.
Since $\mu$ has full support, $\mu([B])>0$.

For $m\geq |B|$, let $R(k,m)$ be the set of
configurations having an occurrence of $B$
entirely contained in $[-k-m,-k-1]$ and another
entirely contained in $[k+1,k+m]$.
The sets $R(k,m)$ increase with $m$.
By $\sigma$-ergodicity, almost every configuration
has occurrences of $B$ arbitrarily far in both
directions. Hence
\[
 \lim_{m\to\infty}\mu(R(k,m))=1.
\]

If $x,y\in R(k,m)$ agree on $[-k-m,k+m]$,
the blocking property implies
\[
 F^t(x)|_{[-k,k]}=F^t(y)|_{[-k,k]}
 \qquad\text{for every }t\geq0.
\]
For each word $w$ on $[-k-m,k+m]$ occurring in
$R(k,m)$, let $y^{(w)}$ be the spatially periodic
configuration obtained by repeating $w$, with
the appropriate alignment.
Since the configuration space is the full shift,
$y^{(w)}$ is admissible and belongs to $R(k,m)$.

The orbit of $y^{(w)}$ is eventually periodic.
Indeed, $F$ commutes with $\sigma$, so all its
iterates belong to the finite set of configurations
with spatial period $2(k+m)+1$.
Let $s_w\geq0$ and $r_w\geq1$ be a preperiod
and a period of this orbit.
There are only finitely many possible words $w$.
Thus, setting
\[
 s=s(k,m):=\max_w s_w,
 \qquad
 r=r(k,m):=\operatorname{lcm}_w r_w,
\]
we obtain
\[ F^{t+r}(x)|_{[-k,k]}=F^t(x)|_{[-k,k]} \qquad \text{for every }x\in R(k,m),\ t\geq s.
\]
For each $a\in\mathbb Z_{/r}$, choose
$t_a\geq s$ with $t_a\equiv a\modulo r$, and define
\[
 c_{m,a}
 :=\mu\bigl(R(k,m)\cap F^{-t_a}([u]_{-k})\bigr).
\]
This quantity does not depend on the choice of $t_a\geq s$ in its residue class.

Let $P\in\mathbb Z[X]$ be an admissible polynomial. Choose $n_0$ so that
$P(n)\geq0$ for every $n\geq n_0$, and set
\[
 b_{N,m}^{P}
 :=
 \frac1N\sum_{n=n_0}^{n_0+N-1}
 \mu\bigl(R(k,m)\cap F^{-P(n)}([u]_{-k})\bigr).
\]
For all sufficiently large $n$, we have
$P(n)\geq s$, and therefore
\[
 \mu\bigl(R(k,m)\cap F^{-P(n)}([u]_{-k})\bigr)
 =c_{m,P(n)\modulo r}.
\]
Since $P$ has integer coefficients,
\[
 P(n+r)\equiv P(n)\modulo{r}.
\]
Consequently, the summand is eventually periodic
as a function of $n$, with period $r$, and
\[ \lim_{N\to\infty}b_{N,m}^{P}
 =L_m^P
 =\frac1r\sum_{j=0}^{r-1}c_{m,P(j)\bmod r}
 =\sum_{a\in\mathbb Z/r\mathbb Z}
   \frac{N_P(r,a)}{r}\,c_{m,a}.
\]

We now pass from the restricted averages to
the full averages
\[
 a_N^P
 :=\frac1N\sum_{n=n_0}^{n_0+N-1}
        \mu(F^{-P(n)}([u]_{-k})).
\]
For every $N$, one has $0\leq a_N^P-b_{N,m}^{P} \leq\mu\left(R(k,m)^c\right)$. Taking $N\to\infty$, we obtain
\[
L_m^P\leq \liminf_{N\to\infty}a_N^P \leq \limsup_{N\to\infty}a_N^P
 \leq L_m^P+\mu\bigl(R(k,m)^c\bigr).
\]
It follows that $\lim_{N\to\infty}a_N^P=\lim_{m\to\infty}L_m^P$.

We have proved convergence on every cylinder.
Cylinder probabilities uniquely determine a measure, therefore the measures
\[
 \frac1N\sum_{n=n_0}^{n_0+N-1}F^{P(n)}\mu
\]
converge weakly to a probability measure $\nu_P^{F,\mu}$.
Changing $n_0$ changes only a bounded number
of terms in each average and hence does not
affect the limit.

Finally, suppose that $P,Q$ satisfy $N_P(r,a)=N_Q(r,a)$ for every $r\geq1$ and $a\in \mathbb Z_{/r}$. For each fixed $k,m$, the period $r(k,m)$
and the coefficients $c_{m,a}$ depend only
on $F,\mu,u,k,m$, not on the polynomial.
Thus we have
\[
 L_m^P =\sum_{a\in\mathbb Z_{/r}}
   \frac{N_P(r,a)}{r}\,c_{m,a}=\sum_{a\in\mathbb Z_{/r}}
   \frac{N_Q(r,a)}{r}\,c_{m,a}=L_m^Q.
\]
Passing to the limit as $m\to\infty$, we obtain $\nu_P^{F,\mu}([u]_{-k})=\nu_Q^{F,\mu}([u]_{-k})$. Since this holds for every cylinder $[u]_{-k}$,
we conclude that $\nu_P=\nu_Q$.
\end{proof}

\begin{remark}
We remark that if $P\in\Z[X]$ is not $X+\alpha$ for some $\alpha\in\Z$, the measure $\nu_P^{F,\mu}$ is not $F$-invariant. Indeed, revisiting the following equality from the last section:
\[
 \nu^{F,\mu}_P\bigl(F^{-(m-h)}(E_{m})\bigr)
 =\alpha\left(
 A^2+B^2-(a-b)^2\frac{N_P(m,h)}{m}
 \right).
\]

\noindent for $m\in\N, \ 0\leq h<m$. If $h<m-1$, $F$-invariance would imply:
\[ \nu^{F,\mu}_P\bigl(F^{-(m-h)}(E_{m})\bigr)
 =\nu^{F,\mu}_P\bigl(F^{-(m-(h+1))}(E_{m})\bigr)\] 
 
\noindent we obtain, equivalently,
\[
N_P(m,h)= N_P(m,h+1) \qquad \forall h \in \llbracket0,m-2\rrbracket,
\]

\noindent which means that $\forall m \in \N, h \in \llbracket0,m-1\rrbracket \ N_P(m,h) = 1$. That is false if  $P\ne X+\alpha$ for some $\alpha\in\Z$.

\end{remark}

\subsection{Cellular automata that distinguish limit measures associated with different polynomials}

Having established convergence, a natural question is whether the limits can differ when $P \not\sim Q$. We answer this question by constructing a simple cellular automaton that distinguishes any two inequivalent polynomials.

Take $\A_W=\{W\}\cup\{0,1\}^2$. Walls $W$ remain fixed. At a non-wall
cell $x_i=(u_i,v_i)$, define
\[
 u_i'=\begin{cases}u_{i-1},&x_{i-1}\ne W,\\v_i,&x_{i-1}= W,
 \end{cases}
 \qquad
 v_i'=\begin{cases}v_{i+1},&x_{i+1}\ne W,\\u_i,&x_{i+1}= W.
 \end{cases}
\]

That is, between two consecutive walls, each 1 travels clockwise at unit speed. This update rule defines a radius-one cellular automaton $F$. Every configuration with walls arbitrarily far in both directions is an equicontinuity point. We are going to consider the action of this cellular automaton on a Bernoulli measure where particles are chosen independently. 

\begin{proposition}\label{prop:bernoulli_separation}
Let $F:\A_W^\Z\to\A_W^\Z$ be the wall cellular automaton. Consider the Bernoulli measure $\mu$ defined by
\[
 \mu([W]_0)=q,\qquad
 \mu([(0,0)]_0)=(1-q)(1-a)(1-b),\qquad
 \mu([(0,1)]_0)=(1-q)(1-a)b
 \]\[
 \mu([(1,0)]_0)=(1-q)a(1-b),\qquad
 \mu([(1,1)]_0)=(1-q)ab,
\]
with $q,a,b\in(0,1)$.

The following statements are equivalent:
\begin{enumerate}
 \item For every pair of admissible polynomials
 $P,Q$, one has
 \[
  \nu^{F,\mu}_P=\nu^{F,\mu}_Q
  \quad\Longleftrightarrow\quad P\sim Q.
 \]
 \item $\mu$ is not $F$-invariant.
 \item $a\ne b$.
\end{enumerate}
\end{proposition}
\begin{proof}
The polynomial limits exist due to Theorem \ref{thm:cesar_equic_converge}, since $\mu$ is
shift-ergodic with full support and $F$ has
equicontinuity points. Moreover,
$P\sim Q$ implies $\nu^{F,\mu}_P=\nu^{F,\mu}_Q$ as we have already established.

Fix $m\ge2$. Let $W_m$ be the set of configurations with walls at positions $0$ and $m+1$ and no wall between them, thus $\mu(W_m)=q^2(1-q)^m$. No condition is imposed on the other bits and, conditional on $W_m$, all bits are independent. 

Define the event
\[
E_m=[W(1,1)(0,0)^{m-1}W]_0 \ \cup \ [W(0,0)^{m-1}(1,1)W]_0
 \]

Put $\alpha=q^2(1-q)^m(1-a)^{m-2}(1-b)^{m-2}$. Tracing the observed bits backwards around the cycle gives
\[
 F^t\mu(E_m)
 =\begin{cases}
  \alpha2ab(1-a)(1-b),&t\equiv0\modulo{m},\\
  \alpha((1-b)^2a^2+(1-a)^2b^2),&t\not\equiv0\modulo{m}.
 \end{cases}
\]
Indeed, in the first case one has that the ones make an integer number of half-turns, ending up with one $1$ in each track, giving a total of $2ab(1-a)(1-b)=2AB$ where to simplify we put $A=a(1-b)$ and $B=b(1-a)$. Otherwise, we have that both $1$s end up in the same track, giving $(1-b)^2a^2+(1-a)^2b^2=A^2+B^2$ (where each term corresponds to starting with the $1$s on the right or the left side). Thus this formula can be written as
\begin{eqnarray*}
  F^t\mu(E_m)&=&\alpha\left( A^2+B^2-(A-B)^2\mathbf{1}_{\{t\equiv0\modulo m\}} \right)\\
 &=& \alpha\left( A^2+B^2-(a-b)^2\mathbf{1}_{\{t\equiv0\modulo m\}} \right).
\end{eqnarray*}

Fix $0\le h<m$ and apply this identity at times $R(n)+m-h$ where $R\in\Z[X]$ is admissible.
Since $F^{-(m-h)}(E_{m})$ is clopen and
$R(n)+m-h\equiv0\modulo{m}$ exactly when $R(n)\equiv h\modulo{m}$, we obtain
\[
 F^t\mu(F^{-m+h}(E_m))  =\alpha\left(
 A^2+B^2-(a-b)^2\mathbf{1}_{\{t\equiv h\modulo m\}}
 \right).
\]

Passing to polynomial averages, we obtain 
\[
 \nu^{F,\mu}_R\bigl(F^{-(m-h)}(E_{m})\bigr)
 =\alpha\left(
 A^2+B^2-(a-b)^2\frac{N_R(m,h)}{m}
 \right).
\]

If $a\ne b$ and $\nu_P=\nu_Q$, the left-hand sides agree,
so $N_P(m,h)=N_Q(m,h)$ for every $m\ge2$ and every $h$.
Hence $P\sim Q$. This proves $(3)\Longrightarrow (1)$.

 If $F\mu=\mu$ then $\nu^{F,\mu}_R=\mu$ for every $R$, in particular
statement (1) fails, for example $X\not\sim X^2$. Thus $(1)\Longrightarrow(2)$.

If $a=b$, conditional on the walls all bits are independent with
the same law. Since $F$ preserves walls and permutes bits,
$F\mu=\mu$. So $(2)\Longrightarrow(3)$.

This proves all three equivalences.
\end{proof}

\bibliographystyle{abbrv}
\bibliography{biblio}

\end{document}